\RequirePackage{iftex}
\ifpTeX
  \PassOptionsToPackage{dvipdfmx}{graphicx}
  \PassOptionsToPackage{dvipdfmx}{xcolor}
  \PassOptionsToPackage{dvipdfmx}{hyperref}
\fi

\documentclass[12pt,a4paper]{amsart}
\usepackage{amssymb,amsmath,amsthm, mathrsfs, calligra}
\usepackage{enumitem}
\usepackage{mathrsfs}
\usepackage{mathtools}
\usepackage[all,cmtip]{xy}
\usepackage[T1]{fontenc}
\usepackage{xcolor}
\usepackage{physics}
\usepackage{stmaryrd}
\usepackage{appendix}
\usepackage{hyperref}
\usepackage{xr-hyper}
\usepackage{aliascnt} 
\usepackage{graphicx}
\usepackage{tikz}
\usetikzlibrary{positioning, intersections, calc, arrows.meta,math} 
\usepackage{adjustbox}
\usepackage{ytableau}
\hypersetup{
	bookmarksnumbered=true,
	pdfborder={0 0 0},
	colorlinks=true,%
 	linkcolor=blue,
 	anchorcolor=blue,
	citecolor=green,
}
\ifpTeX
  \usepackage{pxjahyper}
\fi
\usepackage[margin=1in]{geometry}

\newtheoremstyle{boldhead}
  {}
  {}
  {\itshape}
  {}
  {\bfseries}
  {.}
  { }
  {}

\theoremstyle{boldhead}
\newtheorem{thm}{Theorem}[section]
\newaliascnt{lem}{thm}
\newtheorem{lem}[lem]{Lemma}
\aliascntresetthe{lem}
\newaliascnt{cor}{thm}
\newtheorem{cor}[cor]{Corollary}
\aliascntresetthe{cor}
\newaliascnt{prop}{thm}
\newtheorem{prop}[prop]{Proposition}
\aliascntresetthe{prop}
\newaliascnt{conj}{thm}

\aliascntresetthe{conj}
\newaliascnt{ques}{thm}

\aliascntresetthe{ques}
\newaliascnt{prob}{thm}

\aliascntresetthe{prob}

\newtheoremstyle{capdef}
  {}{}{\normalfont}{}{\bfseries}{.}{ }{} 

\theoremstyle{capdef}
\newaliascnt{defn}{thm}
\newtheorem{defn}[defn]{Definition}
\aliascntresetthe{defn}
\newaliascnt{rmk}{thm}
\newtheorem{rmk}[rmk]{Remark}
\aliascntresetthe{rmk}
\newaliascnt{example}{thm}
\newtheorem{example}[example]{Example}
\aliascntresetthe{example}
\newaliascnt{ex}{thm}

\aliascntresetthe{ex}

\newtheorem*{notation}{Notation and Conventions}
\newtheorem*{AI}{Use of AI}
\newaliascnt{say}{thm}

\aliascntresetthe{say}

\makeatletter
\renewenvironment{proof}[1][Proof]{%
  \par\pushQED{\qed}\normalfont
  \topsep6\p@\@plus6\p@\relax
  \trivlist
  \item[\hskip\labelsep\bfseries #1\@addpunct{.}]%
}{%
  \popQED\endtrivlist\@endpefalse
}
\makeatother

\usepackage[nameinlink,noabbrev]{cleveref}
\crefname{thm}{theorem}{theorems}
\crefname{lem}{lemma}{lemmas}
\crefname{cor}{corollary}{corollaries}
\crefname{prop}{proposition}{propositions}
\crefname{conj}{conjecture}{conjectures}
\crefname{ques}{question}{questions}
\crefname{prob}{problem}{problems}
\crefname{claim}{claim}{claims}
\crefname{defn}{definition}{definitions}
\crefname{rmk}{remark}{remarks}
\crefname{example}{example}{examples}
\crefname{ex}{example}{examples}
\crefname{say}{statement}{statements}
\crefname{step}{step}{steps}
\crefname{appendix}{appendix}{appendices}
\Crefname{appendix}{Appendix}{Appendices}

\crefname{singleappendix}{appendix}{appendices}
\Crefname{singleappendix}{Appendix}{Appendices}
\crefformat{singleappendix}{#2appendix#3}
\Crefformat{singleappendix}{#2Appendix#3}

\DeclareMathOperator{\ct}{ct}

\DeclareMathOperator{\Frac}{Frac}

\DeclareMathOperator{\irr}{irr}

\DeclareMathOperator{\Ker}{Ker}

\DeclareMathOperator{\ord}{ord}

\DeclareMathOperator{\supp}{supp}

\DeclareMathOperator{\sHom}{\mathscr{H}\kern -.3pt \mathit{om}}

\DeclareMathOperator{\sGr}{\mathcal{G}\kern -.3pt\mathit{r}}

\newcommand{\bC}{\mathbb{C}}

\newcommand{\bN}{\mathbb{N}}

\newcommand{\bR}{\mathbb{R}}

\newcommand{\bZ}{\mathbb{Z}}

\newcommand{\cC}{\mathcal{C}}

\newcommand{\cG}{\mathcal{G}}

\newcommand{\cO}{\mathcal{O}}

\newcommand{\cV}{\mathcal{V}}

\newcommand{\ffi}{\mathfrak{i}}

\newcommand{\fk}{\mathfrak{k}}

\newcommand{\fm}{\mathfrak{m}}

\newcommand{\vep}{\varepsilon}
\newcommand{\vph}{\varphi}

  {\end{list}}

\title[Attraction rates of two-dimensional regular local rings]
{Attraction rates of local endomorphisms of two-dimensional regular local rings}
\author{Takahiro Shibata}
\address{Fukushima University, 1, Kanayagawa, Fukushima-city, 960-1296, Japan}
\email{t-shibata@educ.fukushima-u.ac.jp}
\begin{document}

\begin{abstract}
We show that the asymptotic attraction rate of a local endomorphism $\vph: R \to R$ of a two-dimensional regular local ring $R$ with $\vph^2(\fm_R) \neq 0$ is an algebraic integer of degree at most two.
We also give an example of a local endomorphism $\vph: R \to R$ 
of a two-dimensional regular local ring $R$ of positive equicharacteristic 
such that the sequence of attraction rates does not eventually satisfy any linear recurrence,
even after replacing the endomorphism by an iterate.
\end{abstract}

\maketitle

%
%
\section{Introduction}

Let $R$ be a two-dimensional regular local ring and let $\vph: R \to R$ be a local
endomorphism, that is,
a ring homomorphism from $R$ to itself such that $\vph(\fm_R) \subseteq \fm_R$.
Local endomorphisms naturally arise from fixed points of an endomorphism $f: X \to X$ of an algebraic variety (or a complex analytic space) $X$.
If $p \in X$ is a fixed point of $f$,
then the induced endomorphism $f_p^\#: \cO_{X,p} \to \cO_{X,p}$ is a local endomorphism.

The \textit{attraction rate} of $\vph$ is defined by
\[
c(\vph):=\sup\{d\in\bN\mid \vph(\fm_R)\subseteq\fm_R^d\}.
\]
If $\vph$ is induced from a fixed point,
then the attraction rate measures the strength of the attraction near $p$.

Writing $\vph^n$ for the $n$-th iterate, 
we can ask how the sequence $(c(\vph^n))_{n=1}^\infty$ grows.
We define the \textit{asymptotic attraction rate} of $\vph$ by
\[
c_\infty(\vph):=\lim_{n\to\infty} c(\vph^n)^{\frac{1}{n}}.
\]
For an injective local $\bC$-algebra endomorphism $\vph: \bC\llbracket x,y\rrbracket \to \bC\llbracket x,y \rrbracket$, 
Favre and Jonsson
\cite[Theorem A]{FJ07} used the valuative tree and its skewness parametrization from \cite{FJ04}
to prove that $c_\infty(\vph)$ is an algebraic integer of degree at most two
and that there exists a constant $\delta \in (0,1]$ such that 
\[
\delta c_\infty(\vph)^n\le c(\vph^n)\le c_\infty(\vph)^n \quad (n \ge 1).
\]
We say that $\vph$ is superattracting if $c_\infty(\vph)>1$.
For an injective and superattracting local endomorphism $\vph: R \to R$ 
of a two-dimensional complete regular local ring $R$ of equicharacteristic zero,
Gignac and Ruggiero \cite[Theorem A]{GR14} proved that 
the sequence of attraction rates $(c(\vph^n))_{n=1}^\infty$
eventually satisfies an integral linear recurrence.
For dominant non-invertible holomorphic self-maps of normal complex surface germs,
Gignac and Ruggiero \cite[Theorem E]{GR21} proved that the asymptotic attraction
rate, defined by using a quasimonomial valuation, 
is an algebraic integer of degree at most two.

In local algebra, Majidi-Zolbanin, Miasnikov, and Szpiro \cite[Theorem 1]{MMS13}
studied local endomorphisms of finite length of noetherian local rings.
They asked whether $c_\infty(\vph)$ is an algebraic integer 
for a noetherian local ring $R$ and a local endomorphism $\vph: R \to R$ of finite length (cf.~\cite[Question 6]{MMS13}).

In \cite{skew}, the author constructed the skewness parametrization for
arbitrary two-dimensional regular local rings. 
Applying the fixed point theorem of Favre and Jonsson in this setting 
and using the skewness parametrization, 
we obtain the following result.

\begin{thm}\label{thm_quadraticity}
Let $R$ be a two-dimensional regular local ring 
and let $\vph: R \to R$ be a local endomorphism with $\vph^2(\fm_R) \neq 0$.
Then $c_\infty(\vph)$ is an algebraic integer of degree at most two.
Moreover, there is a constant $\delta \in (0,1]$ such that
\[
\delta c_\infty(\vph)^n\le c(\vph^n) \le c_\infty(\vph)^n \quad(n\ge1).
\]
\end{thm}

\begin{rmk}\label{rmk_quadraticity}
If $\vph^2(\fm_R)=0$, then $c(\vph^n)=\infty$ for all $n\ge2$.
Thus $c_\infty(\vph)=\infty$ in this case.
\end{rmk}

\begin{rmk}\label{rmk_reduce_to_completion}
For any local endomorphism $\vph: R \to R$ of a noetherian local ring $R$,
let $\widehat{\vph}: \widehat{R} \to \widehat{R}$ be the induced
local endomorphism on the completion.
Since $\fm_{\widehat{R}}=\fm_R\widehat{R}$ and
$\fm_{\widehat{R}}^q\cap R=\fm_R^q$ for all $q\ge 1$,
we have $c(\vph^n)=c(\widehat{\vph}^n)$ for all $n\ge 1$, and hence
$c_\infty(\vph)=c_\infty(\widehat{\vph})$.
Thus we may always assume that $R$ is complete.
\end{rmk}

\noindent Favre and Jonsson deduced algebraic integrality from their rigidification
theorem \cite[Section 5]{FJ07}. 
For this step we adapt Jonsson's value group argument \cite[Section 8.5]{Jon15}.

Gignac and Ruggiero \cite{GR14} suggested that their
linear recurrence theorem might also hold in positive characteristic.
However, \Cref{example_non_linear_recurrence} shows that 
this is not the case,
even for finite injective superattracting local endomorphisms.
Moreover, the failure persists after replacing the
endomorphism by any positive iterate.

\begin{AI}
During the preparation of this paper, the author used ChatGPT (OpenAI)
to discuss and develop proof strategies and to organize the manuscript.
The author independently checked all content and takes full responsibility
for the manuscript.
\end{AI}

\begin{notation}
Here we collect notation and conventions used in this paper.
For details, see \cite{skew}.
\begin{itemize}
\item
Throughout the paper, we fix a two-dimensional complete regular local ring
$R$ with $K:=\Frac R$,
and a local endomorphism $\vph: R \to R$.
We assume that $\vph^2(\fm_R) \neq 0$ (cf.~\Cref{rmk_quadraticity}).

\item
For $a,b \in \bZ$ with $a \le b$,
set $\llbracket a,b \rrbracket:=\{n \in \bZ \mid a \le n \le b\}$.

\item
For a local endomorphism $\psi: R \to R$, set
$\ffi(\psi):=\psi(\fm_R)R$
and $\fk(\psi):=\Ker(\psi)$.
Our assumption that $\vph^2(\fm_R) \neq 0$ is equivalent to $\ffi(\vph^2)\neq 0$.

\item
For a ring $A$, a \textit{valuation} of $A$ is a map
\[
v:A\to\Gamma\cup\{\infty\},
\]
where $\Gamma$ is an ordered abelian group, such that
$v(0)=\infty$, $v(1)=0$, and
\[
v(fg)=v(f)+v(g),\quad
v(f+g)\ge\min\{v(f),v(g)\}
\quad(f,g\in A).
\]
If $\Gamma=\bR$, it is called a \textit{real valuation}.

\item
For a regular local ring $A$ and $a\in A\setminus\{0\}$,
let $\ord_A(a)$ be the largest nonnegative integer $n$
such that $a\in\fm_A^n$.
Set $\ord_A(0):=\infty$.
Then $\ord_A$ extends to a valuation of $\Frac A$.

\item
For a valuation $v$ of a ring $A$, its \textit{support} is 
$\supp_A(v):=\{f\in A\mid v(f)=\infty\}$.
Note that we do not assume $\supp_A(v)=0$ in the definition of valuations.

\item
A valuation is \textit{non-negative} if it takes non-negative values.

\item
For a non-negative valuation $v$ of a ring $A$, its \textit{center} is 
$\ct_A(v):=\{f\in A\mid v(f)>0\}$.

\item
A valuation $v$ of a local ring $A$ is \textit{non-trivial} if $\supp_A(v) \neq \fm_A$,
and is \textit{centered} if it is non-negative and $\ct_A(v)=\fm_A$.

\item
For a non-negative valuation $v$ of a ring $A$ and a finitely generated ideal
$I\subseteq A$, set $v(I):=\min\{v(f)\mid f\in I\}$.

\item
Let $\widehat{\cV}_R$ denote the collection of non-trivial centered real valuations  of $R$.
It is equipped with the order $v \le w$ defined as $v(f) \le w(f)$ for all $f \in R$,
and the weakest topology such that $v \mapsto v(f)$ is continuous for all $f \in R$.

\item
Let $\cV_R$ denote the subspace of $\widehat{\cV}_R$ consisting of normalized valuations:
\[
\cV_R:=\{v\in\widehat{\cV}_R\mid v(\fm_R)=1\}.
\]

\item
Set $o:=\ord_R$, which is the minimum of $\cV_R$.

\item
An \textit{infinitely near point to $R$} is a two-dimensional regular local ring $A$ such that $R \subseteq A \subseteq K$.
Let $\Omega_R$ denote the collection of infinitely near points to $R$.

\item
For $A \in \Omega_R$, set $b_A:=\ord_A(\fm_R)$ and $v_A:=\ord_A/b_A \in \cV_R$.
Such valuations are called \textit{divisorial valuations}.

\item
Let $\cV_R^\circ \subseteq \cV_R$ denote the collection of non-ends of $\cV_R$.
Valuations in $\cV_R^\circ$ are called \textit{quasimonomial valuations}.

\item
For $v \in \cV_R$, the \textit{skewness} of $v$ is 
\[
\alpha(v):=\sup_{f \in \fm_R \setminus \{0\}} \frac{v(f)}{o(f)}.
\]

\item
A \textit{curve germ} at $R$ is a nonzero principal ideal of $R$.
Let $\cG_R$ denote the collection of curve germs at $R$.

\item
A curve germ $\xi\in\cG_R$ is proper if $\xi\ne(1)$,
and is irreducible if it is a prime ideal.
Let $\cG_R^{\irr}$ denote the collection of irreducible curve germs at $R$.

\item
For $\xi \in \cG_R^{\irr}$, let $v_\xi \in \cV_R$ denote the unique normalized valuation with $\supp_R(v_\xi)=\xi$.
\end{itemize}
\end{notation}

\section{Dynamics on the valuative tree}

In this section, we show that $\vph$ induces a continuous map $\vph^\bullet: \cV_R \to \cV_R$.

\begin{defn}\label{def_eig_pullback}
For $v\in\widehat{\cV}_R$, set $\vph^*v:=v\circ\vph$.
\end{defn}

\begin{defn}\label{defn_att_rate_v}
For $v\in\widehat{\cV}_R$, the \textit{attraction rate of $\vph$ along $v$} is
\[
c(\vph,v):=(\vph^*v)(\fm_R)=v(\vph(\fm_R))=v(\ffi(\vph)).
\]
In particular, $c(\vph)=c(\vph,o)=o(\ffi(\vph))$.
\end{defn}

\begin{prop}\label{prop_rateconti}
The function $c(\vph,\bullet):\cV_R \to [1,\infty]$ is continuous.
\end{prop}

\begin{proof}
Fix a regular system of parameters $x,y$ of $R$. Then
\[
c(\vph,v)=\min\{v(\vph(x)),v(\vph(y))\},
\]
and both evaluation functions are continuous.
\end{proof}

\begin{defn}\label{defn_cont_val}
A valuation $v\in \widehat{\cV}_R$ is \textit{contracted by $\vph$} if
$c(\vph,v)=\infty$. Let $\cC_\vph \subseteq \cV_R$ be the collection of 
valuations in $\cV_R$ contracted by $\vph$.
\end{defn}

\begin{prop}\label{prop_eig_contractedsupport}
$\cC_\vph$ is a finite set of curve valuations.
\end{prop}

\begin{proof}
For $v \in \cV_R$, $v \in \cC_\vph$ if and only if 
$\ffi(\vph) \subseteq \supp_R(v)$.
For any $v \in \cC_\vph$, we have
\[
0 \subset \ffi(\vph) \subseteq \supp_R(v) \subset \fm_R.
\]
So $\cC_\vph=\varnothing$ if $\ffi(\vph)$ is $\fm_R$-primary.
Otherwise, let $\xi_1,\ldots,\xi_r$ be the minimal primes of $\ffi(\vph)$,
which are irreducible curve germs at $R$.
Now $\supp_R(v)$ is a prime ideal of height one,
so it is equal to one of $\xi_1,\ldots,\xi_r$.
Thus $\cC_\vph=\{v_{\xi_1},\ldots,v_{\xi_r}\}$.
\end{proof}

\begin{defn}\label{def_eig_normalizedaction}
For $v \in \cV_R \setminus \cC_\vph$, set
\[
\vph^\bullet v:=\frac{\vph^*v}{c(\vph,v)}\in\cV_R.
\]
\end{defn}

\begin{prop}\label{prop_vphbulletconti}
The map
$\vph^\bullet:\cV_R \setminus\cC_\vph \to \cV_R $ is continuous.
\end{prop}

\begin{proof}
For $f\in R$, we have
\[
(\vph^\bullet v)(f)=\frac{v(\vph(f))}{c(\vph,v)}.
\]
So the assertion follows from \Cref{prop_rateconti}.
\end{proof}

We first establish some basic properties of the ideal $\fk(\vph)$.

\begin{prop}\label{prop_kernel_germ}
Assume that $\fk(\vph) \neq 0$. 
\begin{enumerate}[label=\rm{(\arabic*)}]
\item
$\fk(\vph)$ has height one.
\item
$\fk(\vph^n)=\fk(\vph)$ for all $n\ge1$. 
\item
$\vph^\bullet(v)=v_{\fk(\vph)}$ for any $v \in \cV_R \setminus \cC_\vph$.
\end{enumerate}
\end{prop}

\begin{proof}
Set $\fk:=\fk(\vph)$.
Since $\ffi(\vph^2)\ne0$, we have
\[
(0)\subset\fk\subseteq\fk(\vph^2)\subset\fm_R.
\]
Since $\dim R=2$, $\fk$ has height one and
$\vph^{-1}(\fk)=\fk(\vph^2)=\fk$.
Taking successive preimages gives $\fk(\vph^n)=\fk$ for all $n\ge1$.

For any $v \in \cV_R \setminus \cC_\vph$,
we have
\[
\fk \subseteq \vph^{-1}\bigl(\supp_R(v)\bigr) = 
\supp_R(\vph^*v) \subset \fm_R.
\]
Hence $\supp_R(\vph^*v)=\fk$, and so $\vph^\bullet v=v_\fk$.
\end{proof}

We now extend the map $\vph^\bullet$ continuously to the whole of $\cV_R$.

\begin{defn}\label{defn_contracted_image}
For $v_\xi \in\cC_\vph$, define $\vph^\bullet v_\xi \in \cV_R$ as the normalization of 
$\ord_{R_\xi}\circ \vph$,
where $R_\xi$ is the localization of $R$ at $\xi$.
\end{defn}

\begin{prop}\label{prop_contiextofvphbullet}
The map $\vph^\bullet:\cV_R \to \cV_R$ is continuous.
\end{prop}

\begin{proof}
By \Cref{prop_vphbulletconti}, it is enough to show that 
\[
\lim_{u\to v_\xi}\vph^\bullet u
=\vph^\bullet v_\xi
\]
for any $v_\xi \in \cC_\vph$.
Set $w:=\ord_{R_\xi} \circ \vph$ and write $\xi=(q)$.
Fix $f\in R$.
If $f\in \fk(\vph)$, 
we have 
\[
\lim_{u \to v_\xi}(\vph^\bullet u)(f)=(\vph^\bullet v_\xi)(f)=\infty.
\]
Assume that $f \not\in \fk(\vph)$.
Write $\vph(f)=q^n h$ with $h\notin\xi$.
As $u\to v_\xi$, we have
$u(q)\to v_\xi(q)=\infty$ and $u(h)\to v_\xi(h)<\infty$.
Consequently,
\[
\frac{u(\vph(f))}{u(q)}
=n+\frac{u(h)}{u(q)}\to n=w(f) \quad (u \to v_\xi).
\]
Choose regular parameters $x,y$ of $R$.
At least one parameter, say $x$, lies outside $\fk(\vph)$.
Replacing $y$ by $x+y$ if necessary, both $x$ and $y$ lie outside $\fk(\vph)$.
So we have 
\[
\frac{c(\vph,u)}{u(q)}
=\frac{\min\{u(\vph(x)),u(\vph(y))\}}{u(q)}
\to\min\{w(x),w(y)\}=w(\fm_R) \quad (u \to v_\xi).
\]
Therefore we have
\[
\lim_{u \to v_\xi}(\vph^\bullet u)(f)
=\lim_{u \to v_\xi} \frac{u(\vph(f))}{c(\vph,u)}
=\lim_{u \to v_\xi} \frac{u(\vph(f))}{u(q)}\frac{u(q)}{c(\vph,u)}
=\frac{w(f)}{w(\fm_R)}=(\vph^\bullet v_\xi)(f).
\]
So the assertion follows.
\end{proof}

\section{Asymptotic attraction rates}

In this section, 
we prove some basic facts about the iterates of $\vph^\bullet$ and the asymptotic attraction rate.

\begin{prop}\label{prop_iterate_action}
We have $(\vph^n)^\bullet=(\vph^\bullet)^n$ on $\cV_R$ for all $n \ge 1$.
\end{prop}

\begin{proof}
If $\fk(\vph)\ne0$, \Cref{prop_kernel_germ,prop_contiextofvphbullet}
show that $(\vph^n)^\bullet$ and $\vph^\bullet$ are both constant
with value $v_{\fk(\vph)}$. 
So the assertion is obvious.

Assume that $\fk(\vph)=0$.
Let $v\in\cV_R$ be a valuation with $\supp_R(v)=0$.
Then $\supp_R((\vph^i)^*v)=0$ for every $i\ge1$,
and hence $(\vph^n)^\bullet v=(\vph^\bullet)^n v$.
Since the valuations with the trivial support are dense in $\cV_R$ (cf.~\cite[Theorem 6.8 and Proposition 6.9]{skew}), 
and both $(\vph^n)^\bullet$ and $(\vph^\bullet)^n$ are continuous,
we obtain $(\vph^n)^\bullet=(\vph^\bullet)^n$.
\end{proof}

\begin{prop}\label{prop_eig_cocycle}
Let $v \in \cV_R$ and let $n \in \bN_+$.
Assume that $c(\vph,(\vph^i)^\bullet v)<\infty$ for all $i \in \llbracket 0,n-1 \rrbracket$.
Then
\[
c(\vph^n,v)
=\prod_{i=0}^{n-1}c(\vph,(\vph^i)^\bullet v).
\]
\end{prop}

\begin{proof}
We prove the claim by induction on $n$.
If $n=1$, then the claim is trivial.
So we assume that $n \ge 2$ and the claim holds for smaller integers.
We compute
\begin{align*}
c(\vph^n,v)=\bigl((\vph^{n-1})^*v \bigr)(\vph(\fm_R))
&=c(\vph^{n-1},v) \cdot \bigl((\vph^{n-1})^\bullet v \bigr)(\vph(\fm_R)) \\
&=\prod_{i=0}^{n-2}c(\vph,(\vph^i)^\bullet v) \cdot c(\vph,(\vph^{n-1})^\bullet v) \\
&=\prod_{i=0}^{n-1}c(\vph,(\vph^i)^\bullet v). \qedhere
\end{align*}
\end{proof}

\begin{prop}\label{prop_eig_supermult}
For every $m,n\in\bN_+$, we have 
\[
c(\vph^{m+n}) \ge c(\vph^m)c(\vph^n).
\]
\end{prop}

\begin{proof}
Set $a:=c(\vph^m)$, $b:=c(\vph^n)$.
Then $\vph^m(\fm_R)\subseteq\fm_R^a$ 
and $\vph^n(\fm_R)\subseteq\fm_R^b$.
Hence
\[
\vph^{m+n}(\fm_R)
=
\vph^m(\vph^n(\fm_R))
\subseteq
\vph^m(\fm_R^b)
\subseteq
\fm_R^{ab}.
\]
Therefore $c(\vph^{m+n})\ge ab$.
\end{proof}

\begin{cor}\label{cor_aar_exists}
The limit defining $c_\infty(\vph)$ exists and
\[
c_\infty(\vph)=\sup_{n\ge1}c(\vph^n)^{1/n}.
\]
\end{cor}

\begin{proof}
By \Cref{prop_eig_supermult}, $(c(\vph^n))_n$ is supermultiplicative.
So the assertion follows from Fekete's lemma.
\end{proof}

\section{Eigenvaluations}

In this section, we prove the existence of an eigenvaluation.
First, we recall the following formula:

\begin{thm}[{\cite[Theorem 1.2]{skew}}]\label{thm_tree_transform}
Let $\xi \in \cG^{\irr}_R$ and let $v\in\cV_R$.
Then
\[
v(\xi)=o(\xi)\alpha(v\wedge v_\xi),
\]
where $v \wedge v_\xi$ is the infimum of $\{v,v_\xi\}$.
\end{thm}

\begin{lem}\label{lem_rate_end}
Let $e\in\cV_R \setminus \cC_\vph$ be an end.
Then there exists $u_0 \in [o,e)$ such that $c(\vph,\bullet)$ is constant on $[u_0,e]$.
\end{lem}

\begin{proof}
For any $f\in R$ with $e(f)<\infty$, write
$f=\vep\prod_{j=1}^m h_j^{n_j}$, where $\vep\in R^\times$
and the $h_j$ are irreducible, and set $\xi_j:=(h_j)$.
By \Cref{thm_tree_transform}, we have
\[
u(f)=\sum_{j=1}^m n_j o(h_j)\alpha(u\wedge v_{\xi_j}) \quad (u \in [o,e]).
\]
Since $e(f)<\infty$,  we have $e\wedge v_{\xi_j}<e$ for every $j$.
Taking $u_0 \in [o,e)$ sufficiently close to $e$,
we have $u\wedge v_{\xi_j}=e\wedge v_{\xi_j}$ for every $j$,
 and hence $u(f)=e(f)$.

Choose a regular system of parameters $x,y$ of $R$ with $e(\vph(x)) \le e(\vph(y))$.
Then $e(\vph(x))=c(\vph,e)<\infty$.
Apply this to $\vph(x)$ and, if $e(\vph(y))<\infty$, to $\vph(y)$ as well.
If $e(\vph(y))=\infty$, continuity gives $u(\vph(y))\ge c(\vph,e)$ 
for $u \in [o,e]$ sufficiently close to $e$.
So there exists $u_0 \in [o,e)$ such that $c(\vph,u)=c(\vph,e)$ for all $u \in [u_0,e]$.
\end{proof}

\begin{defn}\label{defn_att_end}
Let $e$ be an end of $\cV_R$. 
For $u<e$, let $\rho_{[u,e]}$ be the retraction of $\cV_R$ onto $[u,e]$ 
(cf.~\cite[2.1.2]{Jon15}).
\begin{enumerate}[label=\rm{(\arabic*)}]
\item
$e$ is a \textit{weakly attracting end} for $\vph$ if $\vph^\bullet e=e$ and there exists $u \in [o,e)$ such that
$x < \rho_{[u,e]}(\vph^\bullet x) \le e$ for all $x\in[u,e)$.
\item
$e$ is a \textit{strongly attracting end} for $\vph$ if $\vph^\bullet e=e$ and  there exists $u \in [o,e)$ such that
$x < \vph^\bullet x \le e$ for all $x\in[u,e)$.
\end{enumerate}
\end{defn}

\begin{defn}\label{defn_eigenval}
An \textit{eigenvaluation} for $\vph$ is a fixed point $v_\star \in \cV_R$ such that 
\begin{enumerate}[label=\rm{(\arabic*)}]
\item
$v_\star$ is quasimonomial, or
\item
$v_\star$ is a strongly attracting end.
\end{enumerate}
\end{defn}

\begin{lem}\label{lem_str_att_end}
Any weakly attracting end is strongly attracting and is not a contracted valuation.
\end{lem}

\begin{proof}
Let $e \in \cV_R$ be a weakly attracting end. 
If $e \in \cC_\vph$, then $e=v_\xi$ for some $\xi\in\cG_R^{\irr}$ 
by \Cref{prop_eig_contractedsupport}.
Since $e=\vph^\bullet e$ is a positive multiple of $\ord_{R_\xi} \circ \vph$,
we have $\xi=\fk(\vph)$. 
But then $\ffi(\vph)\subseteq \supp_R(e)=\fk(\vph)$ and so $\ffi(\vph^2)=0$, 
a contradiction.
Thus $e \not\in \cC_\vph$.

By assumption, 
there exists $u_0<e$ such that, 
setting $\rho:=\rho_{[u_0,e]}$, 
\[
x<\rho(\vph^\bullet x) \le e \quad (x \in [u_0,e)).
\tag{$*$}
\]
Set $c:=c(\vph,e)<\infty$.
By \Cref{lem_rate_end}, there exists $u_1 \in (u_0,e)$
such that $c(\vph,x)=c$ for every $x \in[u_1,e]$.
Then we have
\[
\vph^\bullet x=\frac{\vph^*x}{c}\le\frac{\vph^*e}{c}=\vph^\bullet e=e 
\quad (x \in[u_1,e]).
\]
This and ($*$) imply that $\rho(\vph^\bullet x)=\vph^\bullet x$.
Thus we have
\[
x<\vph^\bullet x \le e \quad (x \in [u_1,e)),
\]
which shows that $e$ is strongly attracting.
\end{proof}

\begin{thm}\label{thm_eigenvaluation}
There exists an eigenvaluation for $\vph$.
\end{thm}

\begin{proof}
By \cite[Corollary~5.59]{skew} and \Cref{prop_contiextofvphbullet},
$\vph^\bullet$ is a continuous self-map of a complete rooted tree $\cV_R$.
By \cite[Theorem~4.5]{FJ07}, 
$\vph^\bullet$ has a quasimonomial fixed point or a weakly
attracting end. 
Then \Cref{lem_str_att_end} implies that there exists an eigenvaluation for $\vph$.
\end{proof}

\begin{thm}\label{thm_eigenval_attraction}
For any eigenvaluation $v_\star \in \cV_R$ for $\vph$, 
we have $c(\vph,v_\star)=c_\infty(\vph)<\infty$.
There exists a constant $0<\delta\le 1$ such that
\[
\delta c_\infty(\vph)^n\le c(\vph^n)\le c_\infty(\vph)^n
\quad(n\ge 1).
\]
If $v_\star$ is an end, there exists a divisorial valuation
$u_0<v_\star$ such that $c(\vph^n,u_0)=c_\infty(\vph)^n$ for all $n\ge 1$.
\end{thm}

\begin{proof}
Set $c:=c(\vph,v_\star)$.
If $v_\star$ is quasimonomial, then $c<\infty$ by
\Cref{prop_eig_contractedsupport}, 
and \Cref{prop_eig_cocycle} shows that $c(\vph^n,v_\star)=c^n$ for every $n\ge 1$.
If $v_\star$ is strongly attracting, then $c<\infty$ by \Cref{lem_str_att_end}. 
Choose a divisorial valuation $u_0<v_\star$ such that $[u_0,v_\star]$ is invariant and
$c(\vph,\bullet)=c$ on $[u_0,v_\star]$, using \Cref{lem_rate_end}.
Note that divisorial valuations are dense in $[o,v_\star]$ (cf.~\cite[Theorem 6.8 and Proposition 6.9]{skew}).
Then \Cref{prop_eig_cocycle} gives $c(\vph^n,u_0)=c^n$ for all $n\ge1$.
In both cases, there exists a quasimonomial valuation $u$ with
$c(\vph^n,u)=c^n$ for all $n\ge 1$.

By the definition of skewness, we have
$o\le u\le\alpha(u)o$, where $\alpha(u)<\infty$ since $u$ is quasimonomial.
So 
\[
c(\vph^n)\le c^n\le\alpha(u)c(\vph^n)\quad(n\ge 1).
\]
Taking $n$-th roots, we obtain $c_\infty(\vph)=c<\infty$ and
\[
\alpha(u)^{-1} c_\infty(\vph)^n \le c(\vph^n) \le c_\infty(\vph)^n \quad (n \ge 1). \qedhere
\]
\end{proof}

\section{Proof of the main theorem}

\begin{proof}[Proof of \Cref{thm_quadraticity}]
Set $c:=c_\infty(\vph)$.
By \Cref{thm_eigenvaluation,thm_eigenval_attraction}, 
there exists an eigenvaluation
$v_\star\in\cV_R$ with $c=c(\vph,v_\star)<\infty$, and there exists $\delta \in (0,1]$ such that 
\[
\delta c^n \le c(\vph^n) \le c^n \quad (n \ge 1).
\]
It remains to show that $c$ is an algebraic integer of degree at most two.

Assume that $v_\star$ is an end. 
By \Cref{thm_eigenval_attraction}, there exists $A \in \Omega_R$ such that 
$c(\vph^n,v_A)=c^n$ for all $n \ge 1$.
Setting $b_A:=\ord_A(\fm_R)\in\bN_+$, we have
\[
c^n=c(\vph^n,v_A)=v_A(\vph^n(\fm_R))\in b_A^{-1}\bZ
\quad(n\ge 1).
\]
In particular, $c$ is rational. 
Write $c=r/s$ for coprime integers $r,s\in\bN_+$.
Then $s^n\mid b_A r^n$, and hence $s^n\mid b_A$ for every $n\ge 1$.
Thus $s=1$ and so $c \in \bN_+$.

If $v_\star$ is quasimonomial, 
we use the value group argument of \cite[Lemma~8.7]{Jon15}. 
The value group $\Gamma_\star$ of $v_\star$
 is a free abelian group of rank $d\in\{1,2\}$.
The relation $\vph^* v_\star=cv_\star$ gives
$c\Gamma_\star\subseteq\Gamma_\star$. 
Multiplication by $c$ on $\Gamma_\star$
therefore induces an integral $d \times d$-matrix.
Its characteristic polynomial vanishes at $c$, 
so $c$ is an algebraic integer of degree at most $d \le 2$.
\end{proof}

\section{A counterexample}

In this section, we give an example of a local endomorphism $\vph: R \to R$ 
such that $(c(\vph^n))_{n=1}^\infty$ does not eventually satisfy any linear recurrence.

\begin{example}\label{example_non_linear_recurrence}
Let $R:=k \llbracket x,y \rrbracket$ with $k$ a field of characteristic $p>0$. 
Define a local $k$-algebra endomorphism $\vph: R \to R$ by
\[
\vph(x):=x^p,\quad
\vph(y):=y^p+x^{p-1}(1+y).
\]
Since $\vph(\fm_R)R$ is $\fm_R$-primary,
$\vph$ is finite, and hence injective.
Thus $\vph$ extends to an endomorphism of $K:=\Frac R$.
Set $z:=(1+y)/x$.
Then we have
\[
\vph(z)
=\frac{1+y^p+x^{p-1}(1+y)}{x^p}
=z^p+z.
\]
Inductively, we obtain
\[
\vph^n(z)=\sum_{j=0}^n \binom{n}{j}z^{p^j} \quad (n \in \bN).
\]
Now $y=xz-1$, so 
\[
\begin{aligned}
\vph^n(y)
&=x^{p^n}\vph^n(z)-1 \\
&= y^{p^n}+\sum_{j=0}^{n-1}\binom{n}{j} x^{p^n-p^j}(1+y^{p^j}) \quad (n \in \bN).
\end{aligned}
\]
Let $v_p$ denote the $p$-adic valuation.
By Lucas's theorem, we have
\[
\max\left\{ j \in \llbracket 0,n-1\rrbracket \mid  p \nmid \binom{n}{j} \right\}=n-p^{v_p(n)} \quad (n \in \bN_+).
\]
So 
\[
\ord_R(\vph^n(x))=p^n,\quad 
\ord_R(\vph^n(y))=p^n-p^{n-p^{v_p(n)}} \quad (n \in \bN_+).
\]
This shows that 
\[
c(\vph^n)=p^n-p^{n-p^{v_p(n)}} \quad (n \in \bN_+).
\]

Set 
\[
a_n:=c(\vph^n)/p^n=1-p^{-p^{v_p(n)}}.
\]
Then we have 
\[
1-\frac{1}{p} \le a_n < 1 \quad (n \in \bN_+),
\]
which shows that $\lim_n a_n^{1/n}=1$ and so $c_\infty(\vph)=p$.
In particular, $\vph$ is superattracting.

Suppose that $(c(\vph^{mn}))_n$ eventually satisfies
a linear recurrence for some $m\in\bN_+$.
Then $(A_n)_n:=(a_{mn})_n$ also eventually satisfies
a linear recurrence.
So there exist $n_0,r\in\bN_+$ and
$c_0,\ldots,c_{r-1}\in\bC$ such that
\[
A_{n+r}=\sum_{i=0}^{r-1}c_i A_{n+i}
\quad(n\ge n_0).
\]
Set $s:=v_p(m)$ and take $N \in \bN_+$ such that $p^N>r$.
Set $b_n:=A_{n+p^N}-A_n$, which satisfies the same linear recurrence.
Now we have
\[
b_n=p^{-p^{s+v_p(n)}}-p^{-p^{s+v_p(n+p^N)}},
\]
so $b_n=0$ if $p^N \nmid n$.
Take $n_1\ge n_0$ such that $v_p(n_1)=N$.
Then $p^N \nmid n_1+k$ for
$k\in\llbracket 1,p^N-1\rrbracket$,
and hence $b_n=0$ for
$n\in\llbracket n_1+1,n_1+p^N-1\rrbracket$.
Therefore the linear recurrence implies that
$b_n=0$ for all $n\ge n_1+1$.
On the other hand, for any sufficiently large integer $L>N$, we have
\[
b_{p^L}=p^{-p^{s+L}}-p^{-p^{s+N}}\neq 0,
\]
a contradiction.
Thus $(c(\vph^{mn}))_n$ does not eventually satisfy
any linear recurrence for any $m\in\bN_+$.
\end{example}


\begin{thebibliography}{MMS13}


\bibitem[FJ04]{FJ04}
C.~Favre and M.~Jonsson,
\emph{The valuative tree},
Lecture Notes in Math.~\textbf{1853}, Springer-Verlag, Berlin, 2004.

\bibitem[FJ07]{FJ07}
C.~Favre and M.~Jonsson, 
Eigenvaluations,
Ann.~Sci.~\'Ecole Norm.~Sup.~(4) \textbf{40} (2007), 309--349.

\bibitem[GR14]{GR14}
W.~Gignac and M.~Ruggiero,
Growth of attraction rates for iterates of a superattracting germ in dimension two,
Indiana Univ.~Math.~J.~\textbf{63} (2014), 1195--1234.

\bibitem[GR21]{GR21}
W.~Gignac and M.~Ruggiero,
\textit{Local dynamics of non-invertible maps near normal surface singularities},
Mem.~Amer.~Math.~Soc.~\textbf{272} (2021), no.~1337, xi+100 pp.

\bibitem[Jon15]{Jon15}
M.~Jonsson,
Dynamics on Berkovich spaces in low dimensions,
in \emph{Berkovich Spaces and Applications},
Lecture Notes in Math.~\textbf{2119}, Springer, Cham, 2015, 205--366.

\bibitem[MMS13]{MMS13}
M.~Majidi-Zolbanin, N.~Miasnikov, and L.~Szpiro,
Entropy and flatness in local algebraic dynamics,
Publ.~Mat.~\textbf{57} (2013), 509--544.

\bibitem[Shi26]{skew}
T.~Shibata, 
Skewness parametrization of the valuative tree of
a two-dimensional regular local ring, 
preprint (2026), arXiv:2612.10584.

\end{thebibliography}
\end{document}